\documentclass[letterpaper]{amsart}
\usepackage{amsmath, amsthm, amsrefs, amssymb, enumitem, mathtools, hyperref, color, comment, pgfplots}
\usepackage[percent]{overpic}
\pgfplotsset{compat=1.18}

\theoremstyle{plain}
\newtheorem{theorem}{Theorem}
\newtheorem{corollary}[theorem]{Corollary}
\newtheorem{lemma}[theorem]{Lemma}
\newtheorem{proposition}[theorem]{Proposition}

\theoremstyle{definition}
\newtheorem{definition}[theorem]{Definition}

\theoremstyle{remark}

\numberwithin{equation}{section}
\numberwithin{theorem}{section}

\DeclareMathOperator{\D}{\mathbb{D}}
\DeclareMathOperator{\C}{\mathbb{C}}

\DeclareMathOperator{\dist}{dist}
\newcommand{\N}{\mathbb N}
\newcommand{\R}{\mathbb R}

\newcommand{\bd}{\partial}
\newcommand{\h}{\mathrm h}

\begin{document}
\title{Hardy number and blow-down limits}

\author{Christina Karafyllia}  
\address{Department of Mathematics, University of Western Macedonia, Kastoria 52100, Greece}
\email{chkarafyllia@uowm.gr}   

\date{\today}

\begin{abstract}
We estimate the Hardy number of a simply connected planar domain $D$ through blow-down limits of its boundary. Specifically, we find domains $U^-$ and $U^+$ arising from such
limits whose Hardy numbers give lower and upper bounds for the Hardy number of $D$,
respectively. Moreover, we prove that this comparison is sharp and obtain further consequences and applications.
\end{abstract}

\maketitle

\section{Introduction}\label{intro}

The Hardy number of a planar domain, introduced by Hansen \cite{Han}, connects the growth of conformal maps with the geometry of their image domains. Let $D\subsetneq \C$ be a simply connected domain and let $f$ be a conformal map from the unit disk $\mathbb{D}$ onto $D$. The \textit{Hardy number} of $D$ is defined by 
\[{\rm h} ( D ) = \sup \left\{ {p > 0:f \in {H^p}\left( \mathbb{D} \right)} \right\},\]
where ${H^p}\left( \mathbb{D} \right)$ denotes the Hardy space with exponent $p>0$ (see  \cite{Dur}). This definition is independent of the choice of $f$. The Hardy number of $D$ takes values in $[1/2, \infty]$ and if $D$ is bounded then  the Hardy number equals infinity. We therefore focus on unbounded domains.

The author and Karamanlis \cite{Karman} proved that $\h(D)$ equals the Bergman number of $D$, which describes the critical exponents for membership in weighted Bergman spaces. Moreover, Burkholder \cite{Burk} proved that ${\rm h}(D)/2$ is the supremum of all $q>0$ for which the $q$-th moment of the exit time of Brownian motion from $D$, started at any fixed point of $D$, is finite.

Therefore, finding the Hardy number of a domain gives important analytic, geometric and probabilistic information about the domain and the corresponding Riemann map. However, determining this number explicitly is generally difficult. Some notable results in this direction characterize the Hardy number of simply connected domains in terms of harmonic measure \cite{Kim}, hyperbolic distance \cite{Kar} and modulus \cite{Kargeom}. More precise estimates for the Hardy number have been proved for certain classes of domains including starlike \cite{Han}, spiral-like \cite{Han2}, comb domains \cite{Karfin}, image regions of K{\oe}nigs maps \cite{Co2}, unbounded H\"{o}lder domains \cite{Karholder} and unbounded quasidisks \cite{Kim}.

In this work, we study the Hardy number of a simply connected domain $D$ through blow-down limits of its boundary. Such limits provide an established method for studying geometry at infinity, with applications to the asymptotic geometry of metric spaces \cite{Pan} and the large-scale behavior of periodic metrics \cite{Bur}. Since the Hardy number is invariant under translations and dilations, it is natural to compare it with the Hardy numbers of domains arising from blow-down limits of $\partial D$. Our main theorem establishes sharp lower and upper bounds in terms of suitable limiting components.

Let $D\subsetneq\mathbb C$ be a simply connected domain and fix $p\in\partial D$. A closed set $Y$ is called  a \textit{blow-down limit} of $\partial D$ centered at $p$ if there exists a sequence of scales $r_n>0$, $n\in \N$, tending to infinity such that the sequence 
\[\frac{\partial D-p}{r_n},\quad n\in\N,\]
converges in the local Hausdorff sense to $Y$. Local Hausdorff convergence is defined in Section \ref{preli}. For this sequence, we set 
\[D_n=\frac{D-p}{r_n},\quad n\in\N.\]

A connected component $U$ of $\C\setminus Y$ is called a \textit{$D$-component}, with respect to the chosen sequence, if there exists $z\in U$ such that $z\in D_n$ for infinitely many $n\in \N$. This definition, introduced in \cite{Karweak}, distinguishes components that originate from $D$ from those that do not. We denote by $\mathcal B_p(D)$ the collection of all $D$-components arising from blow-down limits of $\partial D$ centered at $p$, as the rescaling sequence varies. Our main result gives a sharp comparison between $\h(D)$ and the
Hardy numbers of suitable $D$-components.

\begin{theorem}\label{maininto}
Let $D\subsetneq\mathbb C$ be a simply connected
domain with $\h(D)<\infty$ and let $p\in\partial D$. There exist $U^{-},U^{+}\in \mathcal B_p(D)$ such that
\begin{equation}\label{relmain}
\h(U^{-})\le \h(D)\le \h(U^{+}).
\end{equation}
\end{theorem}

Note that $U^-$ is unbounded, whereas $U^+$ may be bounded, and they may arise from different blow-down limits. Moreover, the assumption  that $\h(D)<\infty$ cannot be omitted because, when $\h(D)=\infty$, it is possible that $\mathcal B_p(D)=\emptyset$. For example, if $S\subsetneq\mathbb C$ is a horizontal strip then $\h(S)=\infty$, every blow-down limit of $\partial S$ is a horizontal line and there are no $S$-components. 

The proof of Theorem \ref{maininto}, given in
Section \ref{main}, combines the hyperbolic-distance characterization
of the Hardy number, a suitable choice of scales along hyperbolic geodesics, and Carathéodory's kernel convergence. In Section \ref{main} we also present some immediate consequences of Theorem \ref{maininto}, involving criteria for infinite Hardy number. For example, if for every blow-down limit of $\partial D$, every $D$-component has infinite Hardy
number, or if no such component exists, then $\h(D)=\infty$.

Subsequently, in Section \ref{sharp} we prove that the comparison in Theorem \ref{maininto} is sharp. For the right half-plane $\mathbb{H}$, equality holds in \eqref{relmain}, since $\mathcal B_0(\mathbb{H})=\{\mathbb{H}\}$. To show that both inequalities in \eqref{relmain} can be strict, we consider the right half-plane minus an infinite number of suitably chosen circular arcs and prove the following result.

\begin{proposition}\label{propi} There is a simply connected domain $D$ with $0\in\partial D$ such that
\begin{equation}\label{hain}
1<\h(D)<\infty,
\end{equation}
and, for every $U\in \mathcal B_0(D)$, $\h(U)\in\{1,\infty\}$.
\end{proposition}

Thus, the Hardy number of $D$ need not coincide with that of
any connected component arising from a fixed-center blow-down limit. In particular, $U^-$ and $U^+$ in Theorem \ref{maininto} cannot always be chosen to be the same. In Section \ref{sharp} we also present examples of domains for which Theorem \ref{maininto} gives the exact value of the Hardy number.

{\bf Acknowledgment.} The author used ChatGPT to assist with checking and improving mathematical arguments and language. The author independently verified the mathematical statements and proofs, wrote the manuscript, and takes full responsibility for its content.

\section{Preliminaries}\label{preli}

\subsection{Blow-down limits}
In this section we introduce local Hausdorff convergence and  blow-down limits of closed sets, following the terminology and the properties proved in \cite[Section 2.1]{Karweak}. Recall that for a set $A$ and a number $\varepsilon>0$, we denote by $N_{\varepsilon}(A)$ the $\varepsilon$-neighborhood of $A$.

\begin{definition}
Let $(Z,d)$ be a metric space. For $n\in \N$, let $Y_n,Y\subset Z$ be closed sets. We say that the sequence $\{Y_n\}_{n\in \N}$ converges in the \textit{local Hausdorff sense} to the set $Y$ if for each point $z_0\in Z$ and for every $R>0$ and $0<\varepsilon<R$ there exists $N\in \N$ such that for every $n\geq N$ we have
\begin{align*}
&Y_n\cap B(z_0,R-\varepsilon)\subset N_\varepsilon(Y\cap B(z_0,R))\,\,\, \textrm{and}\,\,\,Y\cap B(z_0,R-\varepsilon)\subset N_\varepsilon(Y_n\cap B(z_0,R)). 
\end{align*}
\end{definition}

We note that if $(Z,d)$ is a compact metric space, then local Hausdorff convergence and Hausdorff convergence of subsets of $Z$ are equivalent. Also, every sequence of closed subsets of a proper metric space admits a
local Hausdorff convergent subsequence. The following results are proved in \cite[Lemma 2.7]{Karweak} and \cite[Lemma 2.4]{Karweak}, respectively.

\begin{proposition}\label{existencelimits}
Let $(Z,d)$ be a proper metric space. For $n\in \N$, let $Y_n\subset Z$ be closed sets. Then there exists a subsequence $\{Y_{k_n}\}_{n\in \N}$ that converges to a closed set $Y\subset Z$ in the local Hausdorff sense.
\end{proposition}

\begin{proposition}\label{distconvergence}
Let $(Z,d)$ be a metric space. For $n\in \N$, let $Y_n,Y\subset Z$ be closed sets and let $z_n,z\in Z$. Suppose that $\{Y_n\}_{n\in \N}$ converges in the {local Hausdorff sense} to $Y$ and $d(z_n,z)\to 0$ as $n\to \infty$. Then $\dist(z_n,Y_n)\to \dist(z,Y)$ as $n\to \infty$.
\end{proposition}

\begin{definition} Let $X,Y\subset \C$ be closed sets. We say that $Y$ is a \textit{blow-down limit} of $X$ if there is a sequence of points $p_n\in X$ and scales $r_n>0$, $n\in \N$, with  $r_n\to\infty$ as $n\to\infty$ such that the sequence 
\[\frac{X-p_n}{r_n},\quad{n\in\N},\]
converges in the local Hausdorff sense to $Y$. 
\end{definition}

\subsection{D-components}

Let $D\subsetneq \C$ be a domain and $Y$ be a blow-down limit of $\partial D$. Then 
there is a sequence of points $p_n\in \partial D$ and scales $r_n>0$, $n\in\N$,  with  $r_n\to\infty$ as $n\to\infty$ such that  the sequence 
\[\frac{\partial D-p_n}{r_n},\quad{n\in\N},\]
converges in the local Hausdorff sense to $Y$. For $n\in \N$, we set 
\[D_n=\frac{D-p_n}{r_n},\quad  \text{and thus}\quad \partial D_n=\frac{\partial D-p_n}{r_n}.\]

Following \cite{Karweak}, a connected component $U$ of $\C \setminus Y$ is called a \textit{$D$-component} of $\C \setminus Y$ if there exists $z\in U$ such that $z\in D_n$ for infinitely many $n\in \N$. The following result follows from the proof of the second part of  \cite[Lemma 4.1]{Karweak}.

\begin{proposition}\label{simplyconnetced} 
Let $D\subsetneq\C$ be a simply connected domain. For every blow-down limit $Y$ of $\partial D$, every $D$-component of $\C\setminus Y$ is simply connected.
\end{proposition}

Let $\{\Omega_n\}_{n\in \N}$ be a sequence of domains in $\C$ and let $z_0\in \Omega_n$ for every $n\in \N$. The \textit{$z_0$-kernel} of $\{\Omega_n\}_{n\in \N}$ is the union of all domains $U$ containing $z_0$ such that every compact subset of $U$ is contained in $\Omega_n$ for all sufficiently large $n$. This union is either empty or a domain containing $z_0$. We say that the sequence $\{\Omega_n\}_{n\in \N}$ converges to a domain $\Omega\subset {\C}$ in the \textit{Carath\'eodory sense with base at $z_0$} if $\Omega$ is the $z_0$-kernel of every subsequence of $\{\Omega_n\}_{n\in \N}$ \cite[ \S II.5]{Gol}. 

Note that the following result is proved in \cite[Lemma 2.10]{Karweak} for weak tangents of $\partial D$. However, the proof remains the same if instead of weak tangents we take blow-down limits. 

\begin{proposition}\label{d_componentcompact}
Let $D\subsetneq\C$ be a domain and $Y$ be a blow-down limit of $\partial D$. Let $U$ be a $D$-component of $\C\setminus Y$ and $z\in U$. Then after passing to a subsequence, $\{D_{n}\}_{n\in \N}$ converges to $U$ in the Carath\'eodory sense with base at $z$.
\end{proposition}

\subsection{Hardy number and hyperbolic distance}  

We denote the hyperbolic distance on a simply connected domain $D\subsetneq\mathbb C$ by $d_D$ and its hyperbolic density by $ \rho_D$. For the definition and fundamental properties of the hyperbolic metric, we refer to \cite{Bea}. We recall here that the Koebe quarter theorem gives
\begin{equation}\label{eq:koebe}
\frac{1}{2\dist(z,\bd D)}\le \rho_D(z)\le\frac{2}{\dist(z,\bd D)},\quad z\in D.
\end{equation}
By \cite[Theorem 3.7(2)]{Vai} and \eqref{eq:koebe} we have the following estimate.

\begin{proposition}\label{annulus-crossing}
Let $D\subsetneq\C$ be a simply connected domain. Then, for $z,w\in D$, 
\[|z-w|\le \bigl(e^{2d_D(z,w)}-1\bigr)\operatorname{dist}(z,\partial D).\]
\end{proposition}

We will use the following characterization of the Hardy number in terms of the hyperbolic distance which generalizes \cite[Theorem 1.1]{Kar}. 

\begin{theorem}\label{eq:characterization} Let $D\subsetneq\C$ be an unbounded simply connected domain, $a\in D$, and $F_r=D\cap\{z\in \C:|z|=r\}$ for $r>0$. Then
\[ \h(D)=\liminf_{r\to\infty}\frac{d_D(a,F_r)}{\log r}.\]
\end{theorem}

\begin{proof} For $r>0$, let
\[G_r=D\cap \{z\in \C:|z-a|=r\},\quad E_r=G_r-a.\]
Since $0\in D-a$, by \cite[Theorem 1.1]{Kar} and the fact that the Hardy number is invariant under translation \cite{Han}, we have
\[\h(D)=\h(D-a)=\liminf_{r\to\infty}\frac{d_{D-a}(0,E_r)}{\log r}=\liminf_{r\to\infty}\frac{d_{D}(a,G_r)}{\log r}.\]
For $r>|a|$, every path in $D$ joining $a$ to $F_r$ intersects $G_{r-|a|}$, and every path joining $a$ to $G_{r+|a|}$ intersects $F_r$. Consequently,
\[d_D(a,G_{r-|a|})
\le d_D(a,F_r)
\le d_D(a,G_{r+|a|}).\]
Combining the relations above we obtain
\begin{align}
\h(D)=\liminf_{r\to\infty}\frac{d_{D}(a,G_{r+|a|})}{\log (r+|a|)}\ge \liminf_{r\to\infty}\left( \frac{d_{D}(a,F_r)}{\log r}\frac{\log r}{\log (r+|a|)}\right)=\liminf_{r\to\infty}\frac{d_{D}(a,F_r)}{\log r}. \nonumber
\end{align}
Similarly, we prove the converse inequality and thus the desired result follows.
\end{proof}

\section{Auxiliary lemmas}\label{auxi}

In this section we prove some auxiliary results on Carath\'eodory's kernel convergence that we need for the proof of our main theorem. For $a\in\C$ and $r>0$, we denote by $B(a,r)$ the ball $\{z\in\C:|z-a|<r\}$.

\begin{lemma}\label{lem:compact}
Let $D_n\subsetneq \C$, $n\in\N$, be domains and let $\xi_n\in D_n$, $n\in\N$, be a sequence of points for which there are constants $C,c>0$ such that, for every $n\in\N$,
\[|\xi_n|\le C
    \quad {\rm and}\quad
    {\dist}(\xi_n,\partial D_n)\ge c.\]
Then, after passing to a subsequence, $\partial D_n$ converges in the local Hausdorff sense to a closed set $Y$, and $\xi_n\to\xi\in\mathbb C\setminus Y$ as $n\to\infty$. Moreover, $\xi\in D_n$ for all sufficiently large $n\in\N$.
\end{lemma}

\begin{proof}
By Proposition \ref{existencelimits}, after passing to a subsequence, $\partial D_n$ converges to a closed set $Y$ in the local Hausdorff sense. By compactness, since $|\xi_n|\le C$, after passing to a further
subsequence, $\xi_n\to\xi\in\mathbb C$ as $n\to\infty$. Proposition \ref{distconvergence} gives
\[   \operatorname{dist}(\xi,Y)
    =
    \lim_{n\to\infty}
    \operatorname{dist}(\xi_n,\partial D_n)
    \ge c.\]
Thus, $\xi\in\mathbb C\setminus Y$. Since $\xi_n\in D_n$ and
$\operatorname{dist}(\xi_n,\partial D_n)\ge c$ for every $n\in\N$, we have
\[B(\xi_n,c)\subset D_n.\]
For all sufficiently large $n$,
$|\xi_n-\xi|<c/2$, and hence
\[ B(\xi,c/2)\subset B(\xi_n,c)\subset D_n.\]
In particular, $\xi\in D_n$ for all sufficiently large $n\in\N$.
\end{proof}

\begin{lemma}\label{lem:compact1} Let $D_n\subsetneq \C$, $n\in\N$, be simply connected domains that converge to a domain $U\subsetneq \C$ in the Carath\'eodory sense with a fixed base point $\xi \in U$. Let $\xi_n, w_n\in D_n$, $n\in\N$, satisfy
\[\lim_{n\to\infty}\xi_n=\xi \quad {\rm and}  \quad d_{D_n}(\xi_n,w_n)\le C\]
for some constant $C>0$. Then a further subsequence satisfies $w_n\to w\in U$ as $n\to\infty$ and
\[\lim_{n\to\infty}d_{D_n}(\xi_n,w_n)
    =d_U(\xi,w)\le C.\]
\end{lemma}

\begin{proof}
For each $n\in\N$, let $f_n:\mathbb D\to D_n$ be a conformal map such that
\[ f_n(0)=\xi,\quad f_n'(0)>0.\]
By Carath\'eodory's kernel convergence theorem \cite[Theorem II.5.1, p.\ 55]{Gol}, the sequence $f_n$, $n\in\N$, converges locally uniformly in $\D$ to a conformal map $f:\mathbb D\to U$ such that $f(0)=\xi$. Moreover,
the inverse maps, $f^{-1}_n$, converge locally uniformly in $U$ to $f^{-1}$. Set
\[ \alpha_n=f_n^{-1}(\xi_n),
    \quad
    \zeta_n=f_n^{-1}(w_n).\]
    
Since $\xi_n\to\xi\in U$ as $n\to\infty$, local uniform convergence of the
inverse maps gives $\alpha_n\to f^{-1}(\xi)=0$ as $n\to\infty$. So, for  all sufficiently large $n\in\N$, we have
\begin{align*}
   \log\frac{1+|\zeta_n|}{1-|\zeta_n|}
    &= d_{\mathbb D}(0,\zeta_n)
    \le
    d_{\mathbb D}(0,\alpha_n)
    +d_{\mathbb D}(\alpha_n,\zeta_n)\\
    &=
    d_{\mathbb D}(0,\alpha_n)
    +d_{D_n}(\xi_n,w_n)
    \le 1+C
\end{align*}
and thus
\[   |\zeta_n|
    \le
    \frac{e^{C+1}-1}{e^{C+1}+1}
    <1.\]
So, $\zeta_n$ lies in a fixed compact subdisk of $\mathbb D$.
After passing to a further subsequence,
$\zeta_n\to\zeta\in\mathbb D$ as $n\to\infty$. Local uniform convergence of
$f_n$ gives
\[ \lim_{n\to \infty}w_n= \lim_{n\to \infty} f_n(\zeta_n)= f(\zeta)=:w\in U.\]
Finally, we have
\begin{align*}
    \lim_{n\to\infty}d_{D_n}(\xi_n,w_n)
    =
    \lim_{n\to\infty}
    d_{\mathbb D}(\alpha_n,\zeta_n)=
    d_{\mathbb D}(0,\zeta)
    =d_U(\xi,w)
    \le C,
\end{align*}
which completes the proof.
\end{proof}

\begin{lemma}\label{rem:hyperbolic-convergence}
Let $D_n\subsetneq \C$, $n\in\N$, be simply connected domains that converge to a domain $U\subsetneq \C$ in the Carath\'eodory sense with a fixed base point in $U$. If $u_n,v_n\in D_n$, $n\in\N$, satisfy
\[ \lim_{n\to\infty}u_n= u\in U,
    \quad
    \lim_{n\to\infty}v_n= v\in U,\]
then
\[\lim_{n\to\infty}d_{D_n}(u_n,v_n)= d_U(u,v).\]
\end{lemma}

\begin{proof} By Carath\'eodory's  kernel convergence theorem \cite[Theorem II.5.1, p.\ 55]{Gol}, normalized conformal maps
$f_n:\mathbb D\to D_n$ converge locally uniformly to a
conformal map $f:\mathbb D\to U$, and their inverse maps converge
locally uniformly in $U$. Hence
\[f_n^{-1}(u_n)\to f^{-1}(u),
    \quad
    f_n^{-1}(v_n)\to f^{-1}(v)\]
as $n\to \infty$. Consequently,
\[ \lim_{n\to\infty}d_{D_n}(u_n,v_n)=\lim_{n\to\infty}d_{\D}(f_n^{-1}(u_n),f_n^{-1}(v_n))=d_{\D}(f^{-1}(u),f^{-1}(v))= d_U(u,v),\]
which completes the proof.
\end{proof}

\section{Main theorem}\label{main}

We now prove our main result, as it is stated in Section \ref{intro}.

\begin{proof}[Proof of Theorem \ref{maininto}] 
By translation invariance of the Hardy number and the identity  ${\mathcal B_0(D-p)=\mathcal B_p(D)}$, we may assume that $p=0$.

Fix $a\in D$. For $r>|a|$, we set
\[F_r=D\cap \{z\in\C:|z|=r\}
\quad{\rm and}\quad
d(r)=d_D(a,F_r).\]
By Theorem \ref{eq:characterization} we have
\begin{equation}\label{hahy}
\liminf_{r\to\infty}\frac{d(r)}{\log r}=\h(D)=H.
\end{equation}

Note that the hyperbolic distance from $a$ to $F_r$ is attained, and the function $r\mapsto d(r)$ is continuous on $(|a|,\infty)$,
as follows from the maximum-modulus argument in the proof of \cite[Lemma 2.1, pp. 176--177]{Bet}.

\medskip
\noindent
{\bf Step 1:} \emph{Construction of $U^-$ with $\h(U^-)\le H$.}

We choose a sequence $L_n$, $n\in\N$, such that $L_n>\max\{|a|,1\}$ and $L_n\to\infty$ as $n\to\infty$. For $n\in\N$, let
\[c_n=H+\frac1n.\]
Fix $n\in\N$. Since $c_n>H$, \eqref{hahy} implies that
\[\liminf_{r\to\infty}\bigl(d(r)-c_n\log r\bigr)=-\infty.\]
Hence, we can choose $R_n>L_n$ such that
\begin{equation}\label{eq:minus-endpoint}
d(R_n)-c_n\log R_n
\le -c_n(\log L_n+n).
\end{equation}

\begin{figure}
	\begin{overpic}[width=11cm]{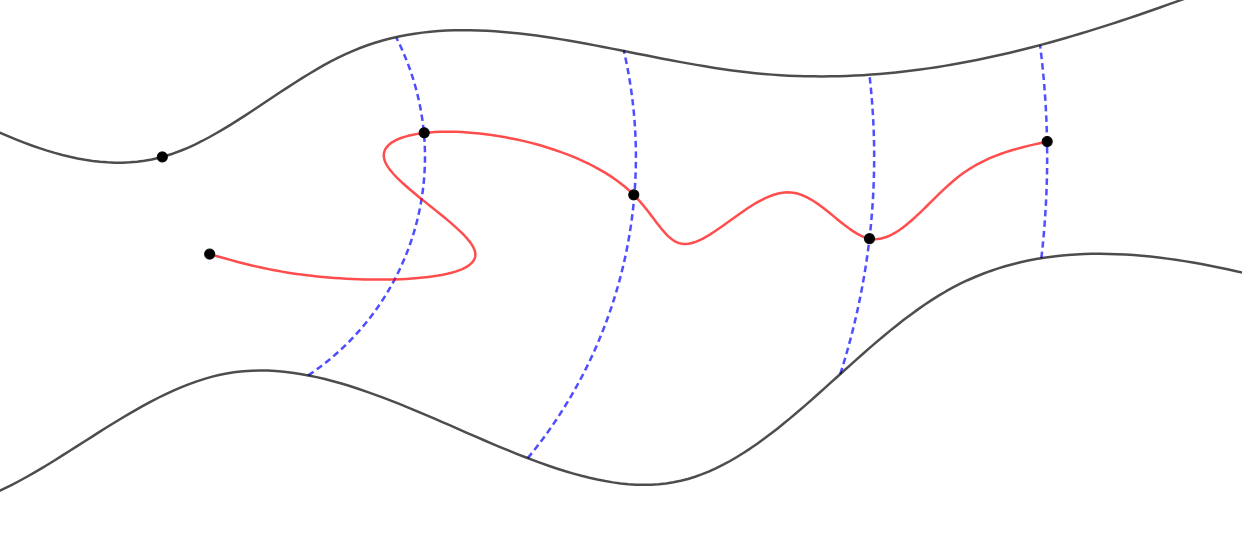}
		\put (12,32) {$0$}	
		\put (16,24) {$a$}
		\put (35,34) {$q_n$}
		\put (52,28) {$z_n$}
		\put (71,29) {$y_{t,n}$}	
		\put (85,33) {$w_n$}	
		\put (25,23) {$\gamma_n$}	
		\put (20,8) {$|z|=L_n$}
		\put (39,2) {$|z|=r_n$}
		\put (65,6) {$|z|=tr_n$}
		\put (82,18) {$|z|=R_n$}	
	\end{overpic}
	\caption{The hyperbolic geodesic $\gamma_n$ from $a$ to $w_n$.}
		\label{geod}
\end{figure}

Choose $w_n\in F_{R_n}$ satisfying $d(R_n)=d_D(a,w_n)$ and denote by  $\gamma_n$ the hyperbolic geodesic joining
$a$ to $w_n$ in $D$. Let $q_n$ be the last intersection of $\gamma_n$ with $F_{L_n}$ when $\gamma_n$ is oriented from $a$ to $w_n$ (see Figure \ref{geod}). So, the subarc of $\gamma_n$ from $q_n$ to $w_n$ lies in $\{z\in\C:|z|\ge L_n\}$. On this compact subarc we choose a point $z_n$ at
which the function 
\[\Phi_n(z)=d_D(a,z)-c_n\log|z|\]
attains its maximum and we set
\[r_n=|z_n|\ge L_n.\]
In particular, we see that $r_n\to\infty$ as $n\to \infty$.

For every point $z$ on the subarc $\gamma_n^*$ of $\gamma_n$ from $z_n$ to $w_n$,
maximality gives
\begin{equation}\label{eq:minus-tail}
0\le d_D(z_n,z)
=d_D(a,z)-d_D(a,z_n)
\le c_n\log\frac{|z|}{r_n}.
\end{equation}
Thus, $|z|\ge r_n$, which implies that $\gamma_n^*\subset\{z\in\C:|z|\ge r_n\}$.
Moreover,
\[\Phi_n(z_n)\ge\Phi_n(q_n)\ge-c_n\log L_n,\]
whereas \eqref{eq:minus-endpoint} implies that
\[\Phi_n(w_n)=d(R_n)-c_n\log R_n\le-c_n(\log L_n+n).\]
Consequently,
\[c_n\log\frac{R_n}{r_n}
=d_D(z_n,w_n)+\Phi_n(z_n)-\Phi_n(w_n)
\ge c_n n.\]
Hence, we deduce that
\begin{equation}\label{eq:minus-room}
\frac{R_n}{r_n}\ge e^n  >1.
\end{equation}

For $1<t\le R_n/r_n$, we choose a point $y_{t,n}\in \gamma_n^*$ such that
$|y_{t,n}|=tr_n$ (see Figure \ref{geod}). By \eqref{eq:minus-tail},
\begin{equation}\label{dlog}
d_D(z_n,y_{t,n})\le c_n\log t.
\end{equation}
Taking $t=e$ and applying Proposition \ref{annulus-crossing} we derive that
\[(e-1)r_n\le |y_{e,n}-z_n|\le \bigl(e^{2c_n}-1\bigr)\operatorname{dist}(z_n,\partial D)\]
and thus
\[\frac{\operatorname{dist}(z_n,\partial D)}{r_n}
\ge \frac{e-1}{e^{2c_n}-1}
\ge \frac{e-1}{e^{2(H+1)}-1}.\]

Set
\[D_n=\frac{D}{r_n},
\quad
\xi_n=\frac{z_n}{r_n}\in D_n.\]
Then 
\[|\xi_n|=1\quad {\rm and}\quad \dist (\xi_n,\partial D_n)\ge \frac{e-1}{e^{2(H+1)}-1}>0.\]

By Lemma \ref{lem:compact}, after passing to a subsequence,
$\partial D_n$ converges in the local Hausdorff sense to
a closed set $Y^-$, and $\xi_n\to\xi\in\C\setminus Y^-$ as $n\to\infty$. Let $U^-$ be the connected component of $\C\setminus Y^-$ containing $\xi$. Then Lemma \ref{lem:compact} implies that $U^-$ is a $D$-component of $\mathbb C\setminus Y^-$. So, $U^-\in\mathcal B_0(D)$.  By Proposition \ref{d_componentcompact}, after passing to a further subsequence and relabeling, $D_n$ converges to  $U^-$ in the Carath\'eodory sense with base at $\xi$.

Fix $t>1$. Then \eqref{eq:minus-room} implies that $tr_n<R_n$ for all sufficiently large $n$. We choose $y_{t,n}\in \gamma_n^*$ with
$|y_{t,n}|=tr_n$, for all sufficiently large $n$. Then \eqref{dlog} gives
\[d_{D_n}\left(\xi_n,\frac{y_{t,n}}{r_n}\right)=d_D(z_n,y_{t,n})
\le c_n\log t \le (H+1)\log t.\]

Since $0\in\partial D_n$ for every $n\in\N$, Proposition \ref{distconvergence} gives $0\in Y^-$. In particular, $U^-\subsetneq\mathbb C$. By Lemma \ref{lem:compact1}, a further subsequence satisfies
\[\lim_{n\to\infty}\frac{y_{t,n}}{r_n}= y_t\in U^-,\quad|y_t|=t\]
and
\[ d_{U^-}(\xi,y_t)=\lim_{n\to\infty}d_{D_n}\left(\xi_n,\frac{y_{t,n}}{r_n}\right)  \le \lim_{n \to\infty} (c_n\log t)= H\log t.\]
Although this further subsequence may depend on $t$, the
domain $U^-$ is fixed, since Carath\'eodory convergence
persists along subsequences.

We have therefore shown that for every $t>1$ there
exists $y_t\in U^-\cap \{z\in\C:|z|=t\}$ with
\[d_{U^-}(\xi,y_t)\le H\log t.\]
In particular, $U^-$ is unbounded and simply connected by Proposition \ref{simplyconnetced}. Therefore, Theorem \ref{eq:characterization} implies that
\[\h(U^-)\le \liminf_{t\to\infty}\frac{d_{U^-}(\xi,y_t)}{\log t}\le H. \]

\medskip
\noindent
{\bf Step 2:} \emph{Construction of $U^+$ with $\h(U^+)\ge H$.}

Fix $r_0>\max\{|a|,1\}$. For $n\in\N$, let
\[b_n=\frac{n}{n+1}H,\quad 
f_n(r)=d(r)-b_n\log r+\log\left(1+\frac nr\right),
\quad r\ge r_0.\]
Since $b_n<H$, \eqref{hahy} gives $d(r)-b_n\log r\to+\infty$, and hence $f_n(r)\to +\infty$ as $r\to\infty$. By continuity, $f_n$ attains its minimum at some $r_n\ge r_0$.

We claim that $r_n\to\infty$ as $n\to \infty$. Otherwise, after passing to a subsequence, $r_n\to s\ge r_0$ as $n\to \infty$. Since
\begin{align*}
f_n(r)-\log n &=d(r)-b_n\log r+\log\left(\frac {r+n}r\right)-\log n \\
&=d(r)-(b_n+1)\log r+\log\left(1+\frac{r}{n}\right),
\end{align*}
by continuity of $d$ we have 
\[\lim_{n\to \infty}(f_n(r_n)-\log n)=d(s)-(H+1)\log s.\]
For every fixed $r\ge r_0$, minimality gives $f_n(r_n)\le f_n(r)$. Thus,
\[\lim_{n\to\infty} (f_n(r_n)-\log n)\le \lim_{n\to\infty} (f_n(r)-\log n)\]
or, equivalently,
\[d(s)-(H+1)\log s\le d(r)-(H+1)\log r.\]
This implies
\[
\liminf_{r\to\infty}\frac{d(r)}{\log r}\ge H+1,
\]
which contradicts \eqref{hahy}. Thus, $r_n\to\infty$ as $n\to \infty$.

For $t\ge 1$, minimality gives $f_n(r_n)\le f_n(tr_n)$. So,
\begin{equation}\label{ankato}
d(tr_n)-d(r_n)\ge b_n\log t+
\log\frac{1+n/r_n}{1+n/(tr_n)}\ge b_n\log t.
\end{equation}
For all sufficiently large $n$, we also have $r_n/e\ge r_0$. Minimality gives $f_n(r_n)\le f_n(r_n/e)$. Thus we have 
\begin{equation}\label{anpano}
d(r_n)-d(r_n/e)\le b_n+
\log\frac{1+en/r_n}{1+n/r_n}\le b_n+1\le H+1.
\end{equation}

Choose $w_n\in F_{r_n}$ satisfying $d(r_n)=d_D(a,w_n)$ and denote by  $\gamma_n$ the hyperbolic geodesic joining
$a$ to $w_n$ in $D$. Let $q_n\in F_{r_n/e} \cap \gamma_n$. By \eqref{anpano},
\[d_D(q_n,w_n)=d(r_n)-d_D(a,q_n)\le d(r_n)-d(r_n/e)\le H+1.\]
Using this bound and Proposition \ref{annulus-crossing} we obtain
\[(1-e^{-1})r_n\le|w_n-q_n|\le \bigl(e^{2(H+1)}-1\bigr)
       \operatorname{dist}(w_n,\partial D).\]
Hence,
\[\frac{\operatorname{dist}(w_n,\partial D)}{r_n}
\ge \frac{1-e^{-1}}{e^{2(H+1)}-1}.\]

Let
\[D_n=\frac{D}{r_n},\quad\xi_n=\frac{w_n}{r_n}\in D_n.\]
Then
\[|\xi_n|=1\quad{\rm and}\quad\dist(\xi_n,\partial D_n)\ge\frac{1-e^{-1}}{e^{2(H+1)}-1}>0.\]
Applying Lemma \ref{lem:compact}, after passing to a subsequence, $\partial D_n$ converges
in the local Hausdorff sense to a closed set $Y^+$,
and $\xi_n\to\xi\in\C\setminus Y^+$ as $n\to\infty$.
Let $U^+$ be the connected component of $\C\setminus Y^+$ containing $\xi$. Lemma \ref{lem:compact} implies that $U^+$ is a $D$-component of $\C\setminus Y^+$ and thus $U^+\in \mathcal B_0(D)$. By Proposition \ref{d_componentcompact}, after passing to a further subsequence, $D_n$ converges to $U^+$ in the Carath\'eodory sense with base at $\xi$. 

Since $0\in\partial D_n$ for every $n\in\N$, by Proposition \ref{distconvergence} we have $0\in Y^+$. Recall that $\xi\in U^+$ and $|\xi|=1$. Fix $w\in U^+$ with $|w|\ge 1$. By Carath\'eodory's kernel convergence,
$w\in D_n$ for all sufficiently large $n$.  By the triangle inequality and \eqref{ankato},
\[\begin{aligned}
d_{D_n}(\xi_n,w)
&=d_D(w_n,r_nw)\ge d_D(a,r_nw)-d_D(a,w_n)\\
&\ge d(|w|r_n)-d(r_n)\ge b_n\log|w|.
\end{aligned}\]
By Lemma \ref{rem:hyperbolic-convergence}, passing to the limit yields
\[d_{U^+}(\xi,w)\ge H\log|w|.\]

By Proposition \ref{simplyconnetced}, $U^+$ is simply connected. If $U^+$ is bounded, then $\h(U^+)=+\infty> H$. If $U^+$ is unbounded, for all $t>1$ sufficiently large, $U^+\cap \{z\in\C:|z|=t\}\ne\emptyset$, and thus
\[d_{U^+}\bigl(\xi,U^+\cap \{z\in\C:|z|=t\}\bigr)
\ge H\log t.\]
Then Theorem \ref{eq:characterization} gives
\[\h(U^+)\ge H.\]

Combining the two steps, we derive that there are $U^{-},U^{+}\in \mathcal B_0(D)$ satisfying
\[ \h(U^-)\le \h(D)\le \h(U^+)\]
and the proof is complete.
\end{proof}

Some immediate consequences of Theorem \ref{maininto} follow.

\begin{corollary}\label{cor123} 
Let $D\subsetneq\mathbb C$ be a simply connected domain and $p\in\partial D$.
\begin{enumerate}[label=\normalfont(\arabic*)]
\item If $\h(U)=\infty$ for every $U\in \mathcal B_p(D)$, then $\h(D)=\infty$.
\item If $\mathcal B_p(D)=\emptyset$, then $\h(D)=\infty$.
\item If there is $a\ge 0$ such that $\h(U)\ge a$ for every $U\in \mathcal B_p(D)$, then $\h(D)\ge a$.
\item If $\h(D)<\infty$ and there is $b\ge 0$ such that 
$\h(U)\le b$ for every $U\in \mathcal B_p(D)$, then $\h(D)\le b$.
\end{enumerate}
\end{corollary}

\section{Sharpness and applications}\label{sharp}

In this section we prove that the comparison in Theorem \ref{maininto} is sharp.

\begin{proof}[Proof of Proposition \ref{propi}] For $n\in\N$, let $R_n=e^{n^2}$ and $a_n=e^{-n}$. We consider the simply connected domain
\[D=\mathbb H\setminus\bigcup_{n=1}^{\infty} K_n,\quad K_n=\{R_ne^{it}:a_n/2\le |t|\le\pi/2\}.\]
First, we prove \eqref{hain}. Under the principal logarithm, $D$ maps conformally onto the domain
\[\Omega=\{x+iy:|y|<\pi/2\}\setminus\bigcup_{n=1}^{\infty}\{n^2+iy:a_n/2\le |y|\le\pi/2\}.\]

For $r>0$, let $F_r=D\cap\{z\in\C:|z|=r\}$. Since $D$ is circularly symmetric with respect to the positive
real axis, the hyperbolic-metric inequality for circular symmetrization gives $\rho_D(|z|)\le \rho_D(z)$ for $z\in D$; see \cite[p. 283]{Clea}. Consequently, $d_D(1,F_r)=d_D(1,r)$ for $r>1$. Moreover, symmetry implies that the hyperbolic geodesic in $D$ joining $1$ to $r$  is the line segment $[1,r]$. This in combination with Theorem \ref{eq:characterization} gives
\begin{align}\label{sx11}
\h(D) &=\liminf_{r\to\infty}\frac{d_D(1,r)}{\log r}=\liminf_{t\to\infty}\frac{d_\Omega(0,t)}{t}=\liminf_{t\to\infty}\frac1t\int_0^t\rho_\Omega(x)dx.
\end{align}

For $n\in\N$, let $I_n=[n^2-1/4,n^2+1/4]$. For every $n\in\mathbb N$ and every $x\in I_n$, \eqref{eq:koebe} implies that
\begin{equation}\label{rhodown}
\rho_\Omega(x)\ge \frac{1}{2\dist(x,\partial\Omega)}=
\frac{1}{2\sqrt{(x-n^2)^2+(a_n/2)^2}}
\end{equation}
and
\begin{equation}\label{rhoup}
\rho_\Omega(x)\le \frac{2}{\dist(x,\partial\Omega)}=
\frac{2}{\sqrt{(x-n^2)^2+(a_n/2)^2}}.
\end{equation}
Moreover, since $\Omega$ is contained in the horizontal strip $S$ of width $\pi$, we infer that, for every $x\in\R$,
\begin{equation}\label{rhoupdown}
\rho_\Omega(x)\ge \rho_S(x)=1;
\end{equation}
see \cite[Example 7.9]{Bea}. For every $x\in\mathbb R\setminus\bigcup_{n=1}^{\infty}I_n$, \eqref{eq:koebe} implies that
\begin{equation}\label{rhoupdown1}
\rho_\Omega(x)\le \frac{2}{\dist(x,\partial \Omega)}\le \frac{2}{1/4}= 8.
\end{equation}
We will also use that, for every $x>1$, 
\begin{equation}\label{log}
\log(2x)\le\operatorname{arsinh}x
=\log\left(x+\sqrt{1+x^2}\right)\le\log(3x).
\end{equation}

Let $t>2$. There is $N\in\N$ such that
\begin{equation}\label{sx12}
N\le \sqrt{t-1/4}< N+1.
\end{equation}
The intervals $I_1,I_2,\dots,I_N$ are pairwise disjoint, their total length is $N/2$ and 
\[\bigcup_{n=1}^NI_n\subset [0,t].\]
Therefore, by \eqref{rhodown}, \eqref{rhoupdown} and \eqref{log} we have
\begin{align}
\int_0^t\rho_\Omega(x)dx &=\int_{[0,t]\setminus\bigcup_{n=1}^N I_n} \rho_\Omega(x)dx+ \int_{\bigcup_{n=1}^N I_n} \rho_\Omega(x)dx \nonumber\\
&\ge t-\frac{N}{2}
+\frac12\sum_{n=1}^N
\int_{I_n}
\frac{dx}{\sqrt{(x-n^2)^2+(a_n/2)^2}}\nonumber\\
&=t-\frac{N}{2}+\sum_{n=1}^{N}
\operatorname{arsinh}\left(\frac1{2a_n}\right)\nonumber\\
&\ge t-\frac{N}{2}+\sum_{n=1}^{N}n
=t+\frac{N^2}{2}.\nonumber
\end{align}
Combining this with \eqref{sx11} and \eqref{sx12} we infer that
\[\h(D)\ge \liminf_{t\to\infty}\frac1t \left( t+\frac{1}{2}(\sqrt{t-1/4}-1)^2 \right)=1+1/2=3/2>1.\]

On the other hand,  there is $M\in\N$ such that
\begin{equation}\label{sx1222}
M\le \sqrt{t+1/4}< M+1.
\end{equation}
The intervals $I_1,I_2,\dots,I_M$ are pairwise disjoint. By \eqref{rhoup}, \eqref{rhoupdown1} and \eqref{log} we have
\begin{align}
\int_0^t\rho_\Omega(x)dx &\le\int_{[0,t]\setminus\bigcup_{n=1}^M I_n} \rho_\Omega(x)dx+ \int_{\bigcup_{n=1}^M I_n} \rho_\Omega(x)dx \nonumber\\
&\le 8t
+2\sum_{n=1}^M
\int_{I_n}
\frac{dx}{\sqrt{(x-n^2)^2+(a_n/2)^2}}\nonumber\\
&\le 8t+4\sum_{n=1}^{M}
\operatorname{arsinh}\left(\frac1{2a_n}\right)\le 8t+4M \log (3/2)+4\sum_{n=1}^{M}n\nonumber\\
&= 8t+ 2M^2+(4 \log (3/2) + 2)M.\nonumber
\end{align}
Combining this with \eqref{sx11} and \eqref{sx1222} we deduce that
\[\h(D)\le \liminf_{t\to\infty}\frac1t ( 8t+2(t+1/4)+(4\log(3/2)+2)\sqrt{t+1/4})=10<\infty. \]
Thus, we have proved \eqref{hain}.

Next, we show that, for every $U\in \mathcal B_0(D)$, $\h(U)\in\{1,\infty\}$. Let $Y$ be a local Hausdorff limit of a sequence
\[Y_j:=\frac{\partial D}{r_j},\quad j\in\N,\]
where $r_j>0$, $j\in\N$, is a sequence of scales tending to $\infty$.
Then $i\mathbb R\subset Y_j$ for every $j\in\N$. If $z\in i\mathbb R$ then $z\in Y_j$ for every $j\in\N$. By Proposition \ref{distconvergence},
\[\dist (z,Y)=\lim_{j\to\infty}\dist(z,Y_j)=0,\]
and hence $z\in Y$. So, $i\mathbb R\subset Y$.

Suppose that $Y\setminus i\mathbb R\ne\emptyset$. Then there exists $z\in Y\setminus i\mathbb R$. By local Hausdorff convergence \cite[Proposition 2.5]{Karweak}, there exist
$z_j\in Y_j$ such that $z_j\to z$ as $j\to\infty$. Since $z\notin i\mathbb R$, we have $z_j\notin i\mathbb R$ for all sufficiently large $j\in\N$. So, for each such $j$ there exists an index $n_j$ such that
\[z_j\in \frac{K_{n_j}}{r_j}.\]
In particular,
\begin{equation}\label{eq:surviving-radius}
\lim_{j\to\infty}\frac{R_{n_j}}{r_j}=\lim_{j\to\infty}|z_j|
= |z|=:\rho>0
\end{equation}
and hence
\[\lim_{j\to\infty}R_{n_j}=\infty.\]
Combining this with the fact that the sequence $R_n$, $n\in\N$, is increasing we infer that $n_j\to\infty$. Moreover, we have 
\begin{equation}\label{supinf}
\lim_{n\to\infty}\frac{R_{n+1}}{R_n}=\lim_{n\to\infty}e^{2n+1}=\infty,
\quad \lim_{n\to\infty}a_n=\lim_{n\to\infty}e^{-n}=0.
\end{equation}
Therefore,
\begin{equation}\label{eq:escaping-radii}
\sup_{n<n_j}\frac{R_n}{r_j}
\le
\frac{R_{n_j-1}}{R_{n_j}}
\frac{R_{n_j}}{r_j}
\to 0 \quad {\rm and} \quad\inf_{n>n_j}\frac{R_n}{r_j}
\ge
\frac{R_{n_j+1}}{R_{n_j}}
\frac{R_{n_j}}{r_j}\to\infty,
\end{equation}
as $j\to\infty$. By \eqref{eq:surviving-radius} and \eqref{supinf} we derive that
\begin{equation}\label{haucon}
K_{n_j}/r_j\to C_\rho :=\{\rho e^{it}:|t|\le\pi/2\}\quad {\rm as}\quad j\to\infty,
\end{equation}
in the Hausdorff sense. 

Let  $w\in C_\rho$. By \eqref{haucon} there are $w_j\in K_{n_j}/r_j\subset Y_j$, $j\in\N$, converging to $w$. By Proposition \ref{distconvergence} we have
\[\dist(w,Y)=\lim_{j\to\infty}\dist(w_j,Y_j)=0, \]
and thus $w\in Y$. Hence, $i\mathbb R\cup C_\rho\subset Y$.

To prove the converse inclusion, let $w\in Y$. If $w\in i\R$ then obviously $w\in i\R\cup C_\rho$. Assume that $w\in Y\setminus i\R$.
By local Hausdorff convergence \cite[Proposition 2.5]{Karweak}, there exist
$w_j\in Y_j$, $j\in\N$, such that $w_j\to w$ as $j\to\infty$.
For all sufficiently large $j$, each $w_j$ belongs
to a rescaled slit $K_{m_j}/r_j$. Since
\[\lim_{j\to\infty}\frac{R_{m_j}}{r_j}=\lim_{j\to\infty}|w_j|=|w|\in(0,\infty),\]
by \eqref{eq:escaping-radii} and the preceding estimate we obtain $m_j=n_j$
for all sufficiently large $j$. This in combination with \eqref{eq:surviving-radius} implies that
$w\in C_{\rho}$ and thus  $Y\subset i\R\cup C_{\rho}$.

So, we have proved that
\[ Y=i\R \quad {\rm or}\quad Y= i\mathbb R\cup C_\rho.\]

We now identify the $D$-components of $\C\setminus Y$. Since $D/r_j\subset\mathbb H$ for every $j\in\N$, the left half-plane is not a $D$-component. If $Y=i\mathbb R$, the only $D$-component is $\mathbb H$, and thus
\[\h(\mathbb H)=1.\]
If $Y=i\mathbb R\cup C_\rho$, the connected components of $\C\setminus Y$ in the right half-plane are
\[V_\rho^-=\{z\in\mathbb H:|z|<\rho\},
\quad
V_\rho^+=\{z\in\mathbb H:|z|>\rho\}.\]
Both are $D$-components since each contains a positive number, and
\[(0,\infty)\subset D/r_j,\quad\text{for every }j\in\N.\]
The component \(V_\rho^-\) is bounded, so $\h(V_\rho^-)=\infty$. For any $b>\rho$,
\[b+\mathbb H\subset V_\rho^+\subset\mathbb H.\]
Hence, by monotonicity and translation invariance of Hardy number \cite{Han}, we have
\[1=\h(\mathbb H)\le \h(V_\rho^+)
\le \h(b+\mathbb H)=1,\]
which implies that $\h(V_\rho^+)=1$. Therefore, we have proved that, for every $U\in\mathcal B_0(D)$, $\h(U)=\infty$ if $U$ is bounded and $\h(U)=1$ if $U$ is unbounded.
\end{proof}

Let $0<\theta< 2\pi$. We define the sector with angular opening equal to $\theta$ by
\[S_{\theta}=\{re^{i\phi}:r>0,\,\,\,|\phi|<\theta/2\}.\]
By \cite{Han} we know that
\[\h(S_{\theta})=\frac{\pi}{\theta}.\]

\begin{figure}
\begin{overpic}[width=9cm]{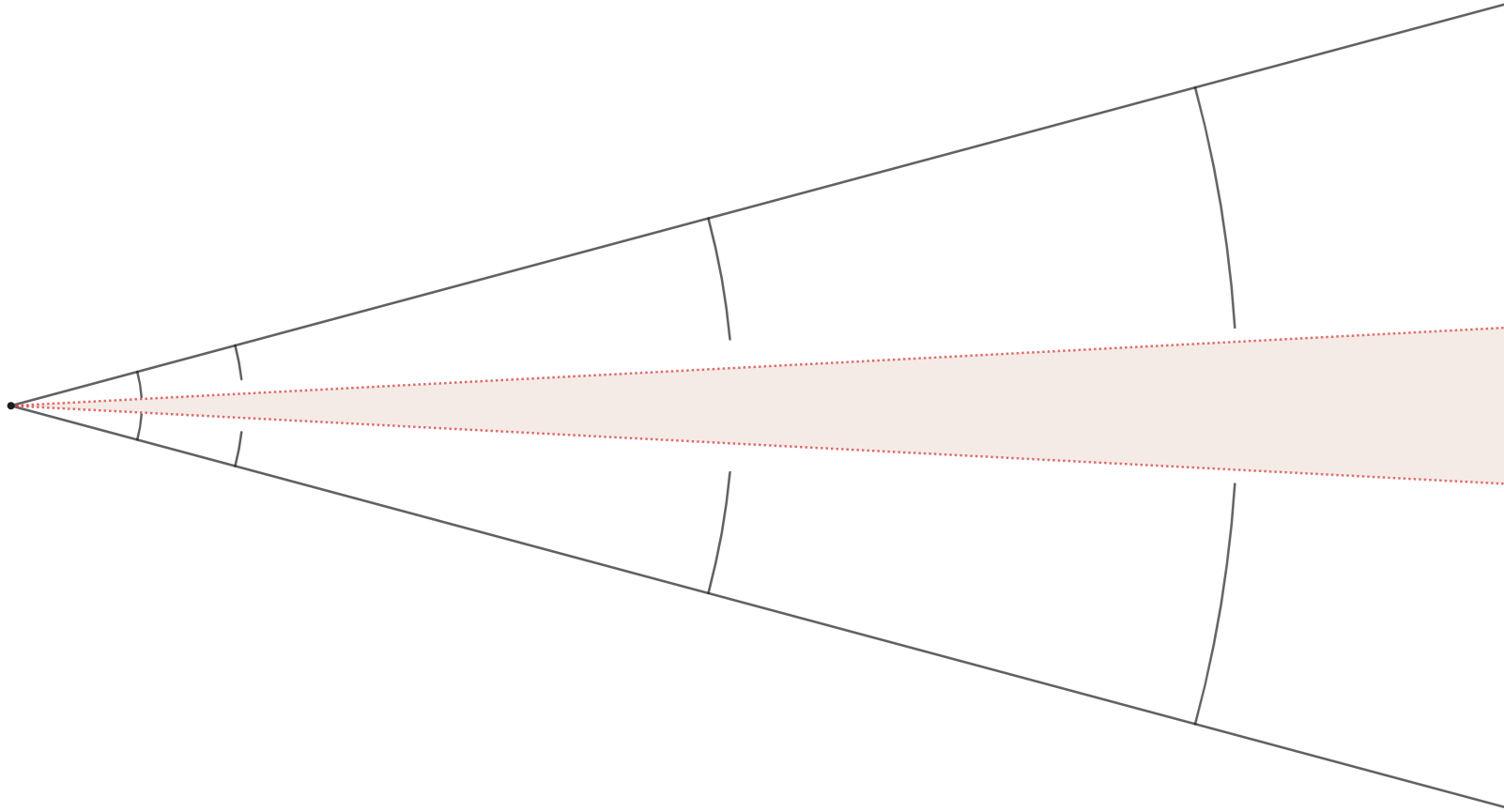}
		\put (0,21) {$0$}	
		\put (75,25) {$S_{\alpha}$}		
	\end{overpic}
	\caption{Slit sector.}
		\label{slitsectorc}
\end{figure}

Let $0<\alpha<\beta<2\pi$ and let $R_n>0$, $n\in\N$, be a strictly increasing sequence tending to infinity. If $a_n\in [\alpha,\beta)$, $n\in\N$, we consider the slit sector (see Figure \ref{slitsectorc})
\begin{equation}\label{sliii}
D=S_{\beta}\setminus\bigcup_{n=1}^{\infty} K_n,\quad K_n=\{R_ne^{it}:a_n/2\le |t|\le\beta/2\}.
\end{equation}

Next, we show that Theorem \ref{maininto} determines exactly the Hardy number of such slit sectors with widely separated slit radii, thereby generalizing the example in \cite[Section 5]{Kar}.

\begin{proposition} If $D$ is a domain of the form \eqref{sliii} satisfying $R_{n+1}/R_n\to \infty$ as $n\to \infty$, then
\[\h(D)=\frac{\pi}{\beta}.\]
\end{proposition}

\begin{proof} Since $S_\alpha\subset D\subset S_\beta$, monotonicity of Hardy number gives
\[\frac{\pi}{\beta}\le \h(D)\le\frac{\pi}{\alpha}<\infty.\]
Let $Y$ be a local Hausdorff limit of a sequence
\[Y_j:=\frac{\partial D}{r_j},\quad j\in\N,\]
where $r_j>0$, $j\in\N$, is a sequence of scales tending to $\infty$. Then arguing as in the preceding proof and passing to a further subsequence such that
\[\lim_{j\to\infty} a_{n_j}= a\in[\alpha,\beta],\]
we deduce that
\[Y=\partial S_{\beta}\quad {\rm or}\quad Y=\partial S_{\beta}\cup \{\rho e^{it}:a/2\le |t|\le\beta/2\}\]
for some $\rho >0$. Also, for every $U\in\mathcal{B}_0(D)$,
\[U=S_{\beta}\quad {\rm or}\quad U=S_{\beta}\setminus \{\rho e^{it}:a/2\le |t|\le\beta/2\}.\]
Choosing $b>\rho/\sin(\beta/2)$, we obtain
\[b+S_\beta\subset S_\beta\setminus\{z\in\C:|z|\le \rho\}
\subset U \subset S_{\beta},\]
and thus $\h(U)=\h(S_{\beta})=\pi/\beta$ for every $U\in\mathcal{B}_0(D)$. Applying Theorem \ref{maininto} we infer  that $\h(D)=\pi/\beta$.
\end{proof}

\end{document}